\documentclass[oneside,a4paper]{amsart} 

\usepackage[T1]{fontenc}
\usepackage{lmodern}
\usepackage[ngerman,main=english]{babel}  
\usepackage[autostyle]{csquotes}
\usepackage{microtype}
\usepackage{amsmath}
\usepackage{mathtools}
\usepackage{amssymb}
\usepackage[mathscr]{euscript}            
\usepackage{mathrsfs}                     
\usepackage{colonequals}
\usepackage{centernot}
\usepackage{wasysym}
\usepackage[only,llbracket,rrbracket,mapsfrom,longmapsfrom]{stmaryrd}
\usepackage{graphicx}
\usepackage{tikz-cd}
\usetikzlibrary{babel}                    
\usepackage{array}
\usepackage{longtable}
\usepackage{booktabs}
\usepackage{pdfpages}
\usepackage{appendix}
\usepackage{enumitem}
\usepackage[a4paper,textwidth=15cm,textheight=22cm,top=3cm,headheight=15.2pt]{geometry}
\ifdefined\UseBibTeX\else
  \usepackage[backend=biber,sorting=nyt,maxbibnames=99]{biblatex}
\fi
\usepackage{thm-restate}                  
\usepackage[hypertexnames=false]{hyperref}                     
\usepackage[capitalise,nameinlink]{cleveref}
\usepackage{orcidlink}

  \defbibheading{bibliography}[\refname]{\section*{#1}} 

\theoremstyle{plain}
\newtheorem{thm}{Theorem}
\newtheorem{prop}{Proposition}[section]
\newtheorem{lemma}[prop]{Lemma}
\newtheorem{cor}[prop]{Corollary}

\theoremstyle{definition}
\newtheorem{definition}[prop]{Definition}

\theoremstyle{remark}
\newtheorem{rem}[prop]{Remark}

\theoremstyle{plain}

\theoremstyle{definition}

\theoremstyle{remark}

\crefname{thm}{Theorem}{Theorems}
\crefname{lemma}{Lemma}{Lemmas}
\crefname{prop}{Proposition}{Propositions}
\crefname{cor}{Corollary}{Corollaries}
\crefname{fct}{Fact}{Facts}
\crefname{conj}{Conjecture}{Conjectures}
\crefname{question}{Question}{Questions}
\crefname{definition}{Definition}{Definitions}
\crefname{notation}{Notation}{Notation}
\crefname{Exc}{Exercise}{Exercises}
\crefname{rem}{Remark}{Remarks}
\crefname{example}{Example}{Examples}

  {\begin{proof}}{\end{proof}}

  {\begin{proof}[Beweisidee]}{\end{proof}}
  
  {\par\medskip\noindent
   \textit{Claim\if\relax\detokenize{#1}\relax\else\ #1\fi.}\ \ignorespaces}%
  {\par}
  {\begin{enumerate}[label=(\alph*),topsep=0pt,partopsep=10pt,itemsep=1ex]}%
  {\end{enumerate}}
  {\begin{enumerate}[label=(\roman*),topsep=0pt,partopsep=5pt,itemsep=0.5ex]}%
  {\end{enumerate}}

\let\phi\varphi
\let\theta\vartheta
\let\epsilon\varepsilon
\let\setminus\smallsetminus
\let\emptyset\varnothing

\let\leq\leqslant
\let\geq\geqslant

\NewCommandCopy{\textOslash}{\O}
\NewCommandCopy{\textSS}{\SS}
\DeclareRobustCommand{\O}{\TextOrMath{\textOslash}{\mathrm{O}}}
\DeclareRobustCommand{\SS}{\TextOrMath{\textSS}{\scriptstyle}}

\newcommand{\df}{\coloneq}                  

\newcommand{\bA}{\mathbf{A}} \newcommand{\bB}{\mathbf{B}}

\newcommand{\bM}{\mathbf{M}} \newcommand{\bN}{\mathbf{N}}  
 \newcommand{\bR}{\mathbf{R}}  
  \newcommand{\bW}{\mathbf{W}} 
 
\newcommand{\Q}{\mathbb{Q}}

\DeclareMathOperator{\Aut}{Aut}

\DeclareMathOperator{\Age}{Age}

     \newcommand{\red}{\mathrm{red}}
\newcommand{\blue}{\mathrm{blue}}

\DeclarePairedDelimiter{\set}{\{}{\}}
\DeclarePairedDelimiterX{\setof}[2]{\{}{\}}{#1 \;\delimsize\vert\; #2}

\newcommand{\bigtimes}{\mathop{\raisebox{-2pt}{\huge$\times$\kern-1pt}}}
\newcommand{\bigboxplus}{\mathop{\raisebox{-2pt}{\scalebox{1.6}{$\kern1pt\boxplus\kern1pt$}}}}

\DeclareMathOperator{\supp}{supp}

\newcommand{\bs}{\mathbf{s}}
\newcommand{\bt}{\mathbf{t}}

\newcommand{\symdiff}{\mathbin{{\hbox{$\scriptstyle\triangle$}}}}

\usepackage{todonotes}

\providecommand{\bN}{\mathbf N}
\providecommand{\bWo}{\mathbf W_{\omega}}
\providecommand{\cK}{\mathcal K}
\providecommand{\Aut}{\operatorname{Aut}}
\providecommand{\Age}{\operatorname{Age}}
\providecommand{\odd}{\operatorname{odd}}
\makeatletter
\@ifundefined{cor}{\theoremstyle{plain}\newtheorem{cor}[thm]{Corollary}}{}
\makeatother

\title[Encodings into finitely homogeneous structures]{Encodings into finitely homogeneous structures:\\
Thomas' Conjecture and profinite quotients}

\author{Roberto Carnevale}
\author{Roman Feller}
\author{Leopold Karl}
\author{Michael Pinsker}

\thanks{\hspace*{-5.2mm} All authors: \textbf{Institut f\"ur Diskrete Mathematik \& Geometrie, Technische Universit\"at Wien}, Vienna (AT).\\
Mail/Orcid: \texttt{roberto.carnevale@tuwien.ac.at}, \texttt{roman.feller@tuwien.ac.at}\orcidlink{0009-0008-4825-8381}, \texttt{leopold.karl@tuwien.ac.at}\orcidlink{0009-0002-0083-4868}, \texttt{michael.pinsker@tuwien.ac.at}\orcidlink{0000-0002-4727-918X}.\\
Funded by the European Union (ERC, POCOCOP, 101071674). Views and opinions expressed are however those
of the author(s) only and do not necessarily reflect those of the European Union or the European Research Council
Executive Agency. Neither the European Union nor the granting authority can be held responsible for them.\\
This research was funded in whole or in part by the Austrian Science Fund (FWF) [10.55776/EFP2661725]. For open access purposes, the author has applied a CC BY public copyright license to any author-accepted manuscript version arising from this submission.\vspace*{1mm}
}



\begin{document}

\begin{abstract}
We construct a countably infinite homogeneous structure in a finite relational language with $2^{\aleph_0}$
reducts up to first-order interdefinability. This refutes Thomas'~conjecture from~\cite{Thomas1991}, which states that such structures can only have a finite number of reducts. Using the same combinatorial mechanism, we moreover construct a homogeneous structure in a finite relational language whose automorphism group admits a continuous homomorphism onto $\{0,1\}^\omega$. In particular, the intersection of all closed subgroups of finite index in this group has infinite index, so the structure is not $G$-finite. Moreover, the group has a subgroup of index $2$ which is not open, so it does not have the small index property.
\end{abstract}

\maketitle
\vspace{-\baselineskip}

\section{Introduction}

A relational structure is \emph{homogeneous} if every
isomorphism between any two of its finite substructures extends to an automorphism.
A \emph{reduct} of a structure $\bA$ is a structure with the same
domain as $\bA$ each of whose relations has a first-order definition
in $\bA$ without parameters. Two structures are \emph{interdefinable}
if each is a reduct of the other. We call a relational  structure \emph{finitely homogeneous} if it is interdefinable with a homogeneous structure in a finite relational language.  Simon Thomas conjectured that
every countable finitely homogeneous structure has
only finitely many reducts up to interdefinability~\cite{Thomas1991}. This conjecture has since been subject to considerable investigation, and has  been confirmed for many of the most prominent homogeneous structures including the order of the rationals $(\mathbb{Q};  <)$~\cite{Frasnay1965, Cameron1976}, the random graph~\cite{Thomas1991}, the random digraph~\cite{Agarwal2016}, the random partially ordered set~\cite{PachPinskerPluhar2014}, the random ordered graph~\cite{BodirskyPinskerPongracz2015}, the  random $k$-uniform hypergraphs~\cite{Thomas1996}, and many more~\cite{JunkerZiegler2008, LinmanPinsker2015, BodirskyJonssonPham2016, Pongracz2017, AgarwalKompatscher2018, BodirskyBradleyWilliamsPinskerPongracz2018, BodirskyBodor2021, Bodor2024, Bodor2026}. The conjecture is furthermore mentioned, for example,  in~\cite{Macpherson2011,BodirskyPinsker2011, BodorKalinaSzabo2017, BodorCameronSzabo2018, MeirPapadopoulosTouchard2023, Cameron2026, Evans2026, HubickaKonecny2026}.
In this paper, we provide a counterexample to the  conjecture.

Thomas' conjecture can be reformulated in terms of permutation groups. Countable finitely homogeneous structures are \emph{$\omega$-categorical}, which implies that their automorphism groups are \emph{oligomorphic}, i.e., act on $n$-tuples with finitely many orbits for all $n\geq 1$. Moreover, for $k\geq 1$, we call a closed subgroup $G$ of the full symmetric group $S_\infty$ on a countable set \emph{$k$-homogeneous} if the orbit of any $n$-tuple under the componentwise action of $G$ is determined by the orbits of its $k$-subtuples. Then Thomas' conjecture is equivalent to the statement: any oligomorphic closed subgroup of $S_\infty$  which is $k$-homogeneous for some $k\geq 1$ is contained only in a finite number of closed subgroups of $S_\infty$.

In our example, a structure which we call $\bM$, for each $n\geq 1$ there is a relation of arity $4^n$ which is first-order definable (and hence, by quantifier elimination, quantifier-free definable)
over the homogeneous ground structure and not definable from the others. The latter fact will be witnessed by   permutations of the domain violating the relation but preserving all others. The main combinatorial step giving rise to these permutations is the Separation
Lemma in Section~\ref{sec:separation}. 

The Separation Lemma is a powerful mechanism that can be used more generally to encode various properties into finitely homogeneous structures. We demonstrate this in Section~\ref{sec:quotients}, where we obtain a finitely homogeneous structure $\bN$ whose automorphism group satisfies several properties for which no finitely homogeneous examples were known. For a topological group $G$, let $G^0$ denote the intersection of its closed subgroups of finite index. We show that there is a continuous homomorphism from $\Aut(\bN)$ onto $\{0,1\}^\omega$; in particular, $G/G^0$ is infinite for $G\df\Aut(\bN)$ (Theorem~\ref{thm:main}). Recall that an $\omega$-categorical structure $\bA$ is \emph{weakly $G$-finite} if for every finite $S\subseteq A$ the group $H^0$ has finite index in $H$, where $H$ is the pointwise stabiliser of $S$ in $\Aut(\bA)$. This notion goes back to Lascar, whose original definition of G-finiteness for theories~\cite[Section~2.3]{Lascar1991} implies the above condition; see~\cite[Section~2.2]{MarimonPinsker2025} for a discussion of the notion. Taking $S=\emptyset$, we see that $\bN$ is not weakly $G$-finite; hence, finitely homogeneous structures need not be (weakly) $G$-finite, although Macpherson considered it conceivable that they all are~\cite[Section~6.6]{Macpherson2011}, and no counterexample was known~\cite[Section~2.2]{MarimonPinsker2025}. It also follows that $\Aut(\bN)$ has $2^{\aleph_0}$ closed normal subgroups and fails the small index property, which states that every subgroup of index less than $2^{\aleph_0}$ is open (Corollary~\ref{cor:sip}). This answers two questions from Macpherson's survey in the negative, namely whether every homogeneous structure in a finite relational language has the small index property, and whether its automorphism group has only finitely many closed normal subgroups~\cite[Question~2.2.7~(1) and~(4)]{Macpherson2011}. The idea is to colour the points of $\bW$, the structure underlying $\bM$, generically with $0$ and $1$, and to forget the colouring whilst remembering for any two blocks of the same length whether their colour sums have the same parity. The Separation Lemma then provides, for every set of lengths, an automorphism which swaps the two parities precisely for the blocks of these lengths. In order to remember the parities in a finite language we use a Fra\"iss\'e limit in which the parity of a set is stored at the largest pair it contains.

Similar techniques also show that the class of reducts of finitely bounded homogeneous structures is not closed under taking model-complete cores; we are going to demonstrate this in a future update of the present paper.

Our construction of $\bM$ builds on the recent example from~\cite{BodirskyHubickaKonecny2026} of a finitely homogeneous relational structure without a precompact Ramsey expansion. The combinatorial source of these ideas is~\cite{BrennerHubickaJahelNesetril2026}, where parity arguments are used to obtain homogeneous structures without a precompact Ramsey expansion in finite languages with function symbols. Our structure $\bM$ does not have a precompact Ramsey expansion either (Theorem~\ref{thm:ramsey}), and we provide a proof in terms of topological groups to complement the original combinatorial proof in~\cite{BodirskyHubickaKonecny2026}. Like the example in~\cite{BodirskyHubickaKonecny2026}, $\bM$ is \emph{finitely bounded}, i.e., whether or not another finite structure embeds into it depends only on its substructures of some bounded finite size. While $\bM$ does have algebraicity (in contrast to the one in~\cite{BodirskyHubickaKonecny2026}), this can be removed by taking a relational wreath product with a countably infinite set without any structure whilst retaining the other mentioned properties (see, e.g., \cite{PinskerRydvalSchobiSpiess2025} or \cite{Bodor2021}). In contrast to $\bM$, the structure $\bN$ has no algebraicity; like $\bM$, it has $2^{\aleph_0}$ reducts and no precompact Ramsey expansion, but it is not finitely bounded (Section~\ref{sec:remarks}).

\section{Trees, splits and blocks}\label{sec:trees}

For a set $X$ we denote the set of functions $X \to \{0,1\}$ by $2^X$. For $x \in 2^X$ and $S\subseteq X$ we write $x|_S \in 2^S$ for the restriction of $x$ to $S$. 

\begin{definition}\label{def:word}
Let $(D;<)$ be a linear order. Put
\[
  T(D)\df\{x\in 2^D\mid \supp(x)\text{ is finite}\},
  \qquad \supp(x)\df\{d\in D\mid x(d)=1\}.
\]
\end{definition}

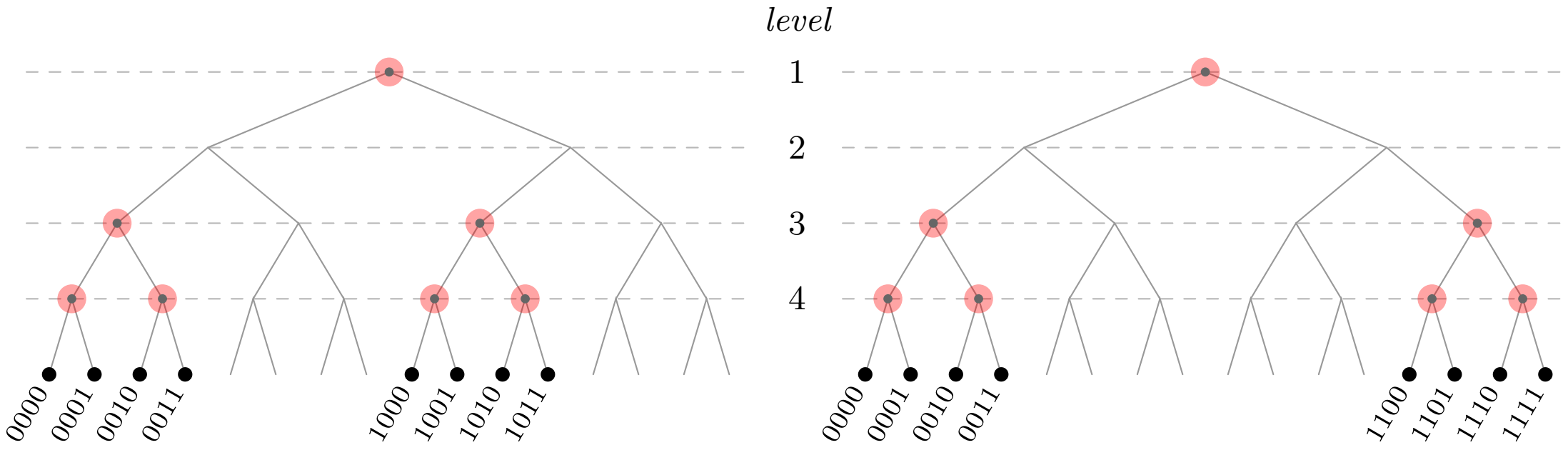
\begin{figure}[htbp]
\centering
\begin{tikzpicture}[
    x=.028\linewidth,y=-7mm,line cap=round,
    word/.style={font=\scriptsize,rotate=60,anchor=east,inner sep=3.8pt}]
  \node[font=\small\itshape] at (0,-.7) {level};
  \foreach \d in {1,2,3,4} {
    \node[font=\small] at (0,\d-1) {$\d$};
    \draw[black!28,dashed] (-17,\d-1) -- (-1,\d-1)
                            (1,\d-1) -- (17,\d-1);
  }

  \foreach \offset/\pos/\prefix in {-9/2/10,9/6/11} {
    \begin{scope}[shift={(\offset,0)}]
      \foreach \y/\step/\row in
        {0/4/{0},1/2/{-4,4},2/1/{-6,-2,2,6},3/.5/{-7,-5,...,7}}
        \foreach \x in \row
          \draw[black!40] (\x-\step,\y+1) -- (\x,\y) -- (\x+\step,\y+1);

      \foreach \p in {(0,0),(-6,2),(\pos,2),(-7,3),(-5,3),
                      (\pos-1,3),(\pos+1,3)} {
        \fill[red,opacity=.36] \p circle (3.8pt);
        \fill[black!60] \p circle (1.2pt);
      }

      \foreach \x/\bits in {-6/00,\pos/\prefix}
        \foreach \dx/\suffix in {-1.5/00,-.5/01,.5/10,1.5/11}
          \fill (\x+\dx,4) circle (1.9pt)
            node[word] {$\bits\suffix$};
    \end{scope}
  }
\end{tikzpicture}
\caption{Two $\{1,3,4\}$-blocks in $T(\{1,2,3,4\})$, i.e., in the leaves of the complete binary tree of height~$4$.
The bold leaves form the standard block on the left and a non-standard
block on the right. The splitting points are highlighted in red.}
\label{fig:blocks}
\end{figure}

We think of the set $T(D)$ as the set of leaves of a binary branching tree whose levels are given by the linear order $(D;<)$; we refer to its elements as \emph{leaves} or \emph{words} interchangeably. If $D$ is finite, $T(D)$ corresponds to the set of leaves of the complete binary tree of height $|D|$, see Figure~\ref{fig:blocks}. 
The \emph{split} of distinct $x,x'\in T(D)$ is defined as 
\[
  \delta_D(x,x')\df\min\{d\in D\mid x(d)\ne x'(d)\}.
\]
An injection $\varphi\colon A\to T(D)$, where $A\subseteq T(D)$, is \emph{split-preserving} if $\delta_D(\varphi(x),\varphi(x'))=\delta_D(x,x')$ for all distinct $x,x'\in A$.

For countable $D$, which suffices for the forthcoming application, the following lemma is a special case of \cite[Theorem~2.7]{DelhommeLaflammePouzetSauer2007}, which deals with arbitrary branching degrees $\leq \omega$. We include the short proof in the binary splitting case for arbitrary linear orders.

\begin{lemma}[Extension]\label{lem:extension}
Every split-preserving map from a finite subset of $T(D)$ to $T(D)$
extends to a split-preserving permutation of $T(D)$.
\end{lemma}
\begin{proof}
Let $\varphi\colon A\to T(D)$ be split-preserving and put
\[
  S\df\bigcup_{x\in A}
  \bigl(\supp (x) \cup\supp (\varphi(x) )\bigr).
\]
We claim that there exists a split-preserving bijection
$\eta\colon 2^S\to 2^S$ such that
\[
  \eta(x|_S)=\varphi(x)|_S
\]
for all $x\in A$. To see this, view $2^S$ as the set of leaves
of the complete binary tree of height $|S|$, with the levels
ordered according to the order on $S$. Since $\varphi$ preserves
splits, it induces an isomorphism between the subtrees spanned
by the leaves $x|_S$ and $\varphi(x)|_S$, respectively, for
$x\in A$. This isomorphism extends to an automorphism of the complete binary tree of height $|S|$ by matching the remaining children of corresponding vertices arbitrarily. Its action on the leaves yields the desired bijection $\eta$.

It immediately follows that the extension
$\tilde\eta\colon T(D)\to T(D)$ of $\eta$ with
\[
  \tilde\eta(x)(d)\df
  \begin{cases}
    \eta(x|_S)(d)&\text{if }d\in S,\\
    x(d)&\text{otherwise}
  \end{cases}
\]
is well defined, since $S$ is finite, and that it is a permutation of $T(D)$ which
preserves splits and extends $\varphi$.
\end{proof}

\begin{definition}\label{def:block}
For a finite set $\Delta\subseteq D$, a \emph{$\Delta$-block} in $T(D)$ is a set
$U \subseteq T(D)$ of size $2^{|\Delta|}$ such that $\delta_D(x,x')\in\Delta$ for all distinct
$x,x'\in U$. The \emph{standard $\Delta$-block} is
$\{x\in T(D)\mid\supp(x)\subseteq\Delta\}$.
\end{definition}

\begin{lemma}\label{Lem:block}
Let $U$ be a $\Delta$-block. The map $U\to 2^\Delta$ given by $x\mapsto x|_\Delta$ is a bijection. For $d\in \Delta$ and $x \in U$ there is a unique element of $U$, which we call $x^d$, such that $x|_\Delta$ and $x^d|_\Delta$ differ precisely at $d$. 
The assignment $x\mapsto x^d$ is a fixed-point-free involution of $U$, and $\delta_D(x,x^d)=d$. In particular, $x(e) = x^d(e)$ for all $e < d$.
\end{lemma}

\begin{proof}
The restriction map is injective since distinct words differ at their split, and bijective since $|U|=|2^{\Delta}|$. 
The remaining assertions follow immediately.
\end{proof}

\begin{rem}
    For a $\Delta$-block $U$, $x\in U$ and $d \in \Delta$, the leaves $x$ and $x^d$ may differ outside of $\Delta$. Indeed, for the $\Delta$-block depicted on the right-hand side of Figure~\ref{fig:blocks}, taking $x=0000$ and $d=1$ we have $x^d=1100$, so they differ at $e=2$, which is not contained in $\Delta$.
\end{rem}

\section{Two trees with common levels and the Separation Lemma}
\label{sec:separation}

We consider two binary trees, a red and a blue one, with the same set
of levels, equipped with two different linear orders. We shall associate
with every finite chain a sequence of levels in each of the two trees.
The two orders agree on the levels associated with any single chain,
but disagree at the first step at which two chains differ.

\begin{definition}\label{def:levels}
Let $L\df\{\bot\}\cup\mathbb{Q}\cup\{\top\}$ with the usual order on $\mathbb{Q}$
and $\bot<q<\top$ for all $q\in\mathbb{Q}$. On the set $D\df L^2$ consider
the two linear orders given by
\begin{align*}
  (p,q)<_{\red}(p',q')
  &\iff p<p'\ \text{ or }\ (p=p'\text{ and }q<q'),\\
  (p,q)<_{\blue}(p',q')
  &\iff p<p'\ \text{ or }\ (p=p'\text{ and }q>q').
\end{align*}
For $c\in\{\red,\blue\}$ put
\[
  D_c\df(D;{<}_c),\qquad T_c\df T(D_c),
\]
and write $\delta_c$ for the split in $T_c$.
Finally, put
\[
  W\df T_{\red}\times T_{\blue}.
\]
\end{definition}

Thus, the two trees have the same set of words. Their split functions
differ since the two orders on the levels are opposite on each set
of the form $\{p\}\times L$.

\begin{definition}\label{def:chain}
A \emph{chain} is a finite subset $\bs\subseteq L$ containing $\top$
and $\bot$. We denote the set of all chains by $\mathcal C$.
Writing the elements of $\bs$ in decreasing order as
\[
  \top=s_0>s_1>\dots>s_n=\bot,
\]
we call $\ell(\bs)\df n$ the \emph{length} of $\bs$ and put
\[
  d_i(\bs)\df(s_{i-1},s_i)\qquad(1\leq i\leq n),
  \qquad
  D_{\bs}\df\{d_1(\bs),\ldots,d_n(\bs)\}.
\]
\end{definition}

For either colour $c$, the map
\[
  \bs\setminus\{\top\}\longrightarrow D_c,\qquad
  s_i\longmapsto d_i(\bs)
\]
is an order embedding, since
\[
  d_1(\bs)>_c d_2(\bs)>_c\dots>_c d_n(\bs).
\]

Moreover, the map $\bs\mapsto D_{\bs}$ is injective, since the chain $\bs$
can be recovered from $D_{\bs}$ by listing the elements of $D_{\bs}$ in
decreasing order of their first entries.

The following observation is the key property of the two orders for our purposes.

\begin{lemma}\label{lem:opposite-maxima}
For any two distinct chains $\bs,\bt\in\mathcal C$, one of the two levels
\[
  \max_{<_{\red}}(D_{\bs}\symdiff D_{\bt}),
  \qquad
  \max_{<_{\blue}}(D_{\bs}\symdiff D_{\bt})
\]
belongs to $D_{\bs}\setminus D_{\bt}$ and the other belongs to
$D_{\bt}\setminus D_{\bs}$, where $\symdiff$ denotes the symmetric difference.
\end{lemma}

\begin{proof}
Let $i$ be least such that $s_i\ne t_i$. Such an $i$ exists even
if the two chains have different lengths, since both end at $\bot$.
The levels
\[
  d_i(\bs)=(s_{i-1},s_i),\qquad
  d_i(\bt)=(s_{i-1},t_i)
\]
belong to $D_{\bs}\setminus D_{\bt}$ and
$D_{\bt}\setminus D_{\bs}$, respectively.

All preceding levels coincide, and all subsequent levels of either
chain have first entry strictly smaller than $s_{i-1}$. Hence, for
either colour $c$,
\[
  \max_{<_c}(D_{\bs}\symdiff D_{\bt})
  =\max_{<_c}\{d_i(\bs),d_i(\bt)\}.
\]
Since $d_i(\bs)$ and $d_i(\bt)$ have the same first entry and different
second entries, their order is reversed when passing from the red
tree to the blue tree.
\end{proof}

\begin{definition}\label{def:chain-block}
Let $\bs\in\mathcal C$. An \emph{$\bs$-block} in $W$ is a product
\[
  U_{\red}\times U_{\blue},
\]
where $U_c$ is a $D_{\bs}$-block in $T_c$ for each
$c\in\{\red,\blue\}$.
We also say that such a block is \emph{induced by} $\bs$, and we call
$\ell(\bs)$ its \emph{length}.
\end{definition}

For every chain $\bs$ there is an $\bs$-block, for example the product
of the two standard $D_{\bs}$-blocks. Conversely, every $\bs$-block
determines $\bs$, since by Lemma~\ref{Lem:block} the set of splits
in either of its factors is precisely $D_{\bs}$.
Every $\bs$-block has cardinality $4^{\ell(\bs)}$.

For integers $a,b$ we write $a\equiv_2 b$ if $a-b$ is even.
For each chain $\bs\in\mathcal C$ define
\[
  f_{\bs}\colon W\longrightarrow\{0,1\},\qquad
  (x,y)\longmapsto
  \prod_{d\in D_{\bs}}x(d)y(d).
\]
Equivalently, $f_{\bs}(x,y)=1$ if and only if
\[
  D_{\bs}\subseteq\supp(x)\cap\supp(y).
\]

\begin{lemma}[Separation Lemma]\label{lem:separation}
For all chains $\bs,\bt\in\mathcal C$ and every $\bt$-block $B$ in $W$
we have
\[
  \sum_{z\in B}f_{\bs}(z)
  \equiv_2
  \begin{cases}
    1&\text{if }\bs=\bt,\\
    0&\text{if }\bs\ne\bt.
  \end{cases}
\]
\end{lemma}

\begin{proof}
Write $B=U_{\red}\times U_{\blue}$.

Suppose first that $\bs=\bt$. By Lemma~\ref{Lem:block}, each of the two
factors contains precisely one word taking the value $1$ at every
level in $D_{\bs}$. Hence, precisely one element of $B$ contributes
$1$ to the sum.

Suppose now that $\bs\ne\bt$. By Lemma~\ref{lem:opposite-maxima}, there
exists a colour $c\in\{\red,\blue\}$ such that
\[
  d\df\max_{<_c}(D_{\bs}\symdiff D_{\bt})
  \in D_{\bt}\setminus D_{\bs}.
\]
In the factor $U_c$ apply the fixed-point-free involution
$u\mapsto u^d$ from Lemma~\ref{Lem:block}, leaving the other factor
unchanged.

We claim that $u$ and $u^d$ agree on $D_{\bs}$.
Indeed, for every $e\in D_{\bs}\cap D_{\bt}$ we have
$u(e)=u^d(e)$ by the definition of the involution, since $e\ne d$.
On the other hand, for every $e\in D_{\bs}\setminus D_{\bt}$,
the maximality of $d$ implies
\[
  e<_c d=\delta_c(u,u^d),
\]
and hence again $u(e)=u^d(e)$.

Consequently, the resulting fixed-point-free involution of $B$
preserves the value of $f_{\bs}$. Hence, the elements of $B$ on which $f_{\bs}$
takes the value $1$ are partitioned into pairs, so the sum is even.
\end{proof}

By summing over all chains of certain lengths, we obtain functions which only see the length of a block.

\begin{lemma}\label{lem:cI}
For every $I\subseteq\omega\setminus\{0\}$ there is a function $c_I\colon W\to\{0,1\}$ such that for every block $B$ in $W$
\[
  \sum_{w\in B}c_I(w)\equiv_2 1
  \quad\Longleftrightarrow\quad
  \text{the length of $B$ belongs to $I$.}
\]
\end{lemma}
\begin{proof}
Denote by $\mathcal S_I$ the set of all chains whose length belongs
to $I$, and let $c_I$ be given by
\[
  c_I(w)\equiv_2\sum_{\bs\in\mathcal S_I}f_{\bs}(w).
\]
Note that for $w=(x,y)$ only finitely many summands are non-zero
since $f_{\bs}(x,y)=1$ implies
$D_{\bs}\subseteq\supp(x)\cap\supp(y)$.
Now let $B$ be a block, and denote by $\bt$ the chain inducing it.
By the Separation Lemma, the sum of $f_{\bs}$ over $B$ is odd
if and only if $\bs=\bt$. Hence, $\sum_{w\in B}c_I(w)$ is odd
if and only if $\bt\in\mathcal S_I$, that is, if and only if $\ell(\bt)\in I$.
\end{proof}

\section{The structures \texorpdfstring{$\bW$}{W}, \texorpdfstring{$\bM$}{M}, and continuum many reducts}\label{sec:W}

We now equip $W$ with finitely many relations to obtain a
homogeneous structure $\bW$ in which, for every $n\geq 1$,
the $4^n$-ary relation $B_n$ consisting of all enumerations
of blocks of length $n$ is definable.
We then construct a countable homogeneous structure $\bM$
on $W\times\{0,1\}$ in a finite relational signature that has
$2^{\aleph_0}$ reducts up to interdefinability.
This adapts a construction of Bodor, Cameron and
Szab\'o from~\cite{BodorCameronSzabo2018}.

\begin{definition}\label{def:W}
We define four partial maps $\lambda_i\colon W^2\to L$ that encode the coordinates of the splitting points in the respective trees. For $w=(x,y)$ and $w'=(x',y')$ in $W$ put
\begin{align*}
  \bigl(\lambda_1(w,w'),\lambda_2(w,w')\bigr)
    &\df \delta_{\red}(x,x') &&\text{if }x\ne x',\\
  \bigl(\lambda_3(w,w'),\lambda_4(w,w')\bigr)
    &\df \delta_{\blue}(y,y') &&\text{if }y\ne y'.
\end{align*}
If $x=x'$, then $\lambda_1$ and $\lambda_2$ are undefined at $(w,w')$; if $y=y'$, then $\lambda_3$ and $\lambda_4$ are undefined at $(w,w')$.

The structure $\bW$ has domain $W$ and the following sixteen quaternary and eight binary relations. For $1\leq i,j\leq 4$ we let
$C_{ij}(w,w',v,v')$ hold if and only if both $\lambda_i(w,w')$ and
$\lambda_j(v,v')$ are defined and
\[
  \lambda_i(w,w')\leq\lambda_j(v,v').
\]
For $1\leq i\leq 4$ and $e\in\{\bot,\top\}$ we let $D_{i,e}(w,w')$
hold if and only if $\lambda_i(w,w')$ is defined and equal to $e$.
\end{definition}

Since $C_{ii}(w,w',w,w')$ holds precisely when $\lambda_i(w,w')$
is defined, both coordinate equality relations have quantifier-free definitions in $\bW$. Indeed, for $w=(x,y)$ and $w'=(x',y')$ we have
\[
  x=x'\ \Longleftrightarrow\ \neg C_{11}(w,w',w,w'),
  \qquad
  y=y'\ \Longleftrightarrow\ \neg C_{33}(w,w',w,w').
\]

We now show that $\Aut(\bW)$ is a semidirect product of two of its subgroups. For either colour $c$ let $S_c$ be the group of split-preserving permutations of $T_c$, and for permutations $g$ of $T_\red$ and $h$ of $T_\blue$ let $g\times h$ be the permutation $(x,y)\mapsto(g(x),h(y))$ of $W$. If $g\in S_\red$ and $h\in S_\blue$, then $g\times h$ preserves the domain and the values of each $\lambda_i$, so it is an automorphism of $\bW$. These automorphisms constitute the first subgroup.

The second subgroup is induced by $\Aut(L;{<})$, which is isomorphic to $\Aut(\Q;{<})$ by restriction. For $\alpha\in\Aut(L;{<})$, the map $L^2\to L^2$, $(p,q)\mapsto(\alpha(p),\alpha(q))$, which by abuse of notation we also denote by $\alpha$, preserves the two orders $<_\red$ and $<_\blue$. Hence, the permutation $\widehat\alpha$ of $W$ given by $\widehat\alpha(x,y)\df(x\circ\alpha^{-1},y\circ\alpha^{-1})$ satisfies

\begin{equation*}\tag{$\ast$}\label{eq:alphahat}
    \lambda_i(\widehat\alpha(w),\widehat\alpha(w'))=\alpha(\lambda_i(w,w'))
    \end{equation*}
    whenever one of the two sides is defined. Since $\alpha$ preserves the order of $L$ and fixes $\bot$ and $\top$, it follows that $\widehat\alpha$ is an automorphism of $\bW$.
    
    \begin{lemma}\label{lem:autW}
    We have
    $$
    \Aut(\bW)\cong(S_\red\times S_\blue)\rtimes\Aut(L;{<}),
    $$
    where $\alpha\in\Aut(L;{<})$ acts on $S_\red\times S_\blue$ by conjugation, i.e., by $g\times h\mapsto\widehat\alpha\circ(g\times h)\circ\widehat\alpha^{-1}$. An isomorphism from the right-hand side to $\Aut(\bW)$ is given by $((g,h),\alpha)\mapsto(g\times h)\circ\widehat\alpha$.
    \end{lemma}
    
    \begin{proof}
    Since $\alpha\mapsto\widehat\alpha$ is a homomorphism, it suffices to find a homomorphism $\rho\colon\Aut(\bW)\to\Aut(L;{<})$ with kernel $\set{g\times h\mid g\in S_\red,\,h\in S_\blue}$ such that $\rho(\widehat\alpha)=\alpha$ for all $\alpha\in\Aut(L;{<})$.
    
    To define $\rho$, let $\varphi\in\Aut(\bW)$. Since $\varphi$ preserves the relations $C_{ij}$ and their complements, it preserves the domain of each $\lambda_i$ and all comparisons between values of the $\lambda_i$. Moreover, each $\lambda_i$ takes every value $p\in L$, since $\lambda_i((x,x),(x',x'))=p$ if $x$ and $x'$ are the words with supports $\emptyset$ and $\set{(p,p)}$. Hence, there is a unique $\rho(\varphi)\in\Aut(L;{<})$ such that
    $$
    \lambda_i(\varphi(w),\varphi(w'))=\rho(\varphi)\bigl(\lambda_i(w,w')\bigr)
    $$
    whenever one of the two sides is defined. By uniqueness, $\rho$ is a homomorphism, and $\rho(\widehat\alpha)=\alpha$ for all $\alpha\in\Aut(L;{<})$ by \eqref{eq:alphahat}.
    
    The kernel of $\rho$ consists of the automorphisms of $\bW$ that preserve the values of each $\lambda_i$. So it contains $g\times h$ for all $g\in S_\red$ and $h\in S_\blue$. Conversely, let $\psi$ be in the kernel. Since both coordinate equality relations have quantifier-free definitions in $\bW$, we have $\psi=g\times h$ for permutations $g$ of $T_\red$ and $h$ of $T_\blue$. Both are split-preserving, since $\psi$ preserves the values of each $\lambda_i$.
    \end{proof}

\begin{prop}\label{prop:homW}
The structure $\bW$ is countable and homogeneous.
\end{prop}
\begin{proof}
Since $D$ is countable and words have finite support, $W$ is countable.
Let $\varphi\colon \bA\to\bB$ be an isomorphism between finite substructures
of $\bW$. Denote by $\Lambda(A)$ the set of all $\lambda_i(a,a')$ for $1\leq i \leq 4$ and $a,a' \in A$, whenever the value is defined, and define $\Lambda(B)$ similarly. The assignment
\[
  \lambda_i(w,w')\longmapsto\lambda_i(\varphi(w),\varphi(w'))
\]
induces an order isomorphism from $\Lambda(A)$ onto $\Lambda(B)$.
Indeed, the $C_{ij}$ record which $\lambda_i$ are defined and all possible comparisons between them.
The relations $D_{i,e}$ ensure that $\top$ (respectively $\bot$) is contained in $\Lambda(A)$ if and only if it is contained in $\Lambda(B)$ and that the order isomorphism fixes it.

Thus, we may extend $\Lambda(A)\to\Lambda(B)$ to an automorphism $\alpha$ of $(L;{<})$. By \eqref{eq:alphahat}, $\psi\df\widehat\alpha^{-1}\circ\varphi$ is a partial isomorphism of $\bW$ that preserves each defined $\lambda_i$. Since both coordinate equality relations have quantifier-free definitions in $\bW$, it follows that
    $$
    \psi(x,y)=(g(x),h(y)),\quad(x,y)\in A,
    $$
    where $g$ and $h$ are injections defined on the projections of $A$ to $T_\red$ and $T_\blue$, respectively.
    
    Both maps $g,h$ preserve splits of the respective trees, so by Lemma~\ref{lem:extension} they extend to split-preserving permutations $\bar g$ and $\bar h$ of $T_\red$ and $T_\blue$, respectively. It follows that $\widehat\alpha\circ(\bar g\times\bar h)$ is an automorphism of $\bW$ extending $\varphi$.
\end{proof}

\begin{definition}\label{def:Bn}
For $n\geq 1$ let $B_n\subseteq W^{4^n}$ consist of all enumerations
of blocks in $W$ induced by chains of length $n$.
\end{definition}

\begin{lemma}\label{lem:definable}
For every $n\geq 1$ the relation $B_n$ is definable
in $\bW$.
\end{lemma}
\begin{proof}
    Let $\varphi$ be an automorphism of $\bW$. By Lemma~\ref{lem:autW}, there are $\alpha\in\Aut(L;{<})$, $g\in S_\red$ and $h\in S_\blue$ such that $\varphi=(g\times h)\circ\widehat\alpha$. Therefore, $\varphi$ maps every block induced by a chain $\bs$ to a block induced by the chain $\alpha(\bs)$, which has the same length. Hence, $B_n$ is preserved by every automorphism of $\bW$. Since $\bW$ is countable and homogeneous in a finite relational language, it is $\omega$-categorical, so $B_n$ is definable in $\bW$ by the theorem of Ryll-Nardzewski, Engeler and Svenonius.
\end{proof}

We are now ready to define the structure $\bM$ that has continuum many reducts up to interdefinability. We remark that it can be shown that already $\bW$ has continuum many reducts. We proceed with the structure $\bM$ as it simplifies the proof and makes it conceptually clearer. 

\begin{definition}\label{def:M}
Put $M\df W\times\{0,1\}$ and denote by $\pi$ and $\varepsilon$ the
projections of $M$ onto $W$ and $\{0,1\}$, respectively.
The structure $\bM$ has domain $M$ and the following sixteen quaternary
and nine binary relations. For every $k$-ary relation symbol $R$ in
the signature of $\bW$ we put
\[
  R^{\bM}(z_1,\ldots,z_k)\quad\Longleftrightarrow\quad
  R^{\bW}(\pi(z_1),\ldots,\pi(z_k)).
\]
Moreover, we let $E(z,z')$ hold if and only if
$\varepsilon(z)=\varepsilon(z')$.
\end{definition}

By the observation following Definition~\ref{def:W} we have
\[
  \pi(z)=\pi(z')\quad\Longleftrightarrow\quad
  \neg C_{11}^{\bM}(z,z',z,z')\ \wedge\
  \neg C_{33}^{\bM}(z,z',z,z').
\]

\begin{prop}\label{prop:homM}
The structure $\bM$ is homogeneous.
\end{prop}
\begin{proof}
Let $\varphi\colon \bA\to\bB$ be an isomorphism between finite substructures
of $\bM$. Since the relations $\pi(z)=\pi(z')$ and $\varepsilon(z)=\varepsilon(z')$ have
quantifier-free definitions in $\bM$, the assignments
\[
  \pi(a)\longmapsto\pi(\varphi(a)),\qquad
  \varepsilon(a)\longmapsto\varepsilon(\varphi(a)),\qquad a\in A,
\]
induce bijections $g\colon\pi(A)\to\pi(B)$ and
$h\colon\varepsilon(A)\to\varepsilon(B)$, respectively.
By the definition of the relations of $\bM$ the map $g$ is an
isomorphism between finite substructures of $\bW$. Hence, by
Proposition~\ref{prop:homW} it extends to an automorphism $\bar g$
of $\bW$. Extending $h$ to a permutation $\bar h$ of $\{0,1\}$,
we obtain an automorphism $\bar g\times\bar h$ of $\bM$ extending
$\varphi$.
\end{proof}

\begin{definition}\label{def:Qn}
For $n\geq 1$ let $Q_n\subseteq M^{4^n}$ consist of all tuples
$(z_1,\ldots,z_{4^n})$ such that
\[
  (\pi(z_1),\ldots,\pi(z_{4^n}))\in B_n
  \qquad\text{and}\qquad
  \sum_{i=1}^{4^n}\varepsilon(z_i)\equiv_2 0.
\]
\end{definition}

\begin{lemma}\label{lem:definableQ}
For every $n\geq 1$ the relation $Q_n$  is definable in $\bM$.
\end{lemma}
\begin{proof}
By the proof of Proposition~\ref{prop:homM}, every automorphism of $\bM$ is of the form $g\times h$, where $g$ is an automorphism of $\bW$ and $h$ is a permutation of $\{0,1\}$. 
By Lemma~\ref{lem:definable}, $g$ preserves $B_n$. Moreover, since $4^n$ is even, applying $h$ to the second coordinates does not
change the parity of their sum. Hence, every automorphism of $\bM$ preserves $Q_n$. Since $\bM$ is $\omega$-categorical as well, $Q_n$ is definable in $\bM$.
\end{proof}

For every $I \subseteq \omega\setminus \{0\}$ we define $\bR_I\df(M;(Q_n)_{n\in I})$, a first-order reduct of $\bM$. 

\begin{lemma}\label{lem:independence}
For every $n\geq 1$ there exists a permutation of $M$ that preserves $Q_m$ for every $m\ne n$ but violates $Q_n$.
\end{lemma}

\begin{proof}
Let $c_n:=c_{\{n\}}$ be the function from Lemma~3.6.
Define an involution $h$ of $M$ by 
\[
  h(w,i):=(w,(i+c_n(w))\bmod 2).
\]
Let $m\geqslant 1$ and let $(z_1,\ldots,z_{4^m})\in Q_m$.
Denote by $B$ the block enumerated by
$(\pi(z_1),\ldots,\pi(z_{4^m}))$.
Note that $\pi\circ h=\pi$ and that
\[
  \sum_{i=1}^{4^m}\varepsilon(h(z_i))
  \equiv_2
  \sum_{i=1}^{4^m}\varepsilon(z_i)+\sum_{w\in B}c_n(w)
  \equiv_2
  \sum_{w\in B}c_n(w).
\]
By Lemma~\ref{lem:cI}, the latter sum is odd if and only if $m=n$.
Hence, $h$ preserves $Q_m$ for every $m\neq n$ and violates $Q_n$.
\end{proof}

We obtain the following.

\begin{thm}\label{thm:reducts}
For all $I,J\subseteq\omega\setminus\{0\}$ we have
\[
  \bR_I\text{ is a first-order reduct of }\bR_J
  \quad\Longleftrightarrow\quad I\subseteq J.
\]
In particular, $\bM$ has $2^{\aleph_0}$ reducts up to interdefinability.
\end{thm}

\begin{proof}
The implication from right to left is immediate. If $n\in I\setminus J$,
the involution from the proof of Lemma~\ref{lem:independence} is an
automorphism of $\bR_J$ violating $Q_n$, so $Q_n$ is not definable in $\bR_J$.
Thus, distinct $I$ yield non-interdefinable reducts. 
\end{proof}

\begin{rem}
As mentioned in the introduction, the structure $\bM$ is finitely bounded. Indeed, it suffices to
check embeddability on substructures of size at most six.
The relations $C_{ij}$ then induce a consistent total preorder
on the splitting coordinates, realisable in $L$ respecting
the predicates $D_{i,e}$, since any three coordinates involve
at most six elements. In either tree, the prescribed splits
can be realised recursively by partitioning at the least split
into two classes, which is justified by considering triples.
Likewise, $E$ is an equivalence relation with at most two classes,
providing the final coordinate.
\end{rem}

\section{Ramsey expansions of \texorpdfstring{$\bM$}{M}}\label{sec:ramsey}

We will now show that $\bM$ does not admit a precompact homogeneous
Ramsey expansion. Here, a homogeneous expansion $\bM^*$ of $\bM$ is \emph{precompact} if
every finite substructure of $\bM$ has, up to isomorphism, only finitely many
expansions that embed into $\bM^*$. We use the Ramsey property for embeddings.

\begin{thm}\label{thm:ramsey}
Every homogeneous Ramsey expansion of $\bM$ has infinitely many
pairwise non-isomorphic one-element substructures.
\end{thm}
\begin{proof}
Consider the continuous group action of $\Aut(\bM)$ on the compact space $\{0,1\}^M$ given by 
\[
    (g,c) \mapsto c \circ g^{-1}.
\]
For $I\subseteq\omega\setminus\{0\}$ denote by $X_I\subseteq \{0,1\}^M$ the set of all
colourings $c\colon M\to\{0,1\}$ such that for every $n\geq 1$ and every $(z_1,\ldots,z_{4^n})\in Q_n$ we have
\[
  n\in I
  \quad\Longleftrightarrow\quad
   \sum_{i=1}^{4^n}c(z_i)\equiv_2 1.
\]
Observe that each $X_I$ is non-empty as it contains the colouring $c_I\circ\pi$, where $c_I$ is the function from Lemma~\ref{lem:cI}. 
Further, $X_I$ is closed in $\{0,1\}^M$. 
By Lemma~\ref{lem:definableQ} every automorphism of $\bM$ preserves
each $Q_n$, so each $X_I$ is invariant under the action of $\Aut(\bM)$ on $\{0,1\}^M$.

Let $\bM^*$ be a homogeneous Ramsey expansion of $\bM$. By Kechris, Pestov and Todor\v cevi\'c~\cite[Proposition~4.2]{KechrisPestovTodorcevic2005}, its automorphism group $G\df\operatorname{Aut}(\bM^*)$ is extremely amenable. Since $G$ is a subgroup of $\Aut(\bM)$, the action of $\Aut(\bM)$ induces an action of $G$ on $\{0,1\}^M$. This action restricts to each $X_I$, and by extreme amenability of $G$ it fixes some $x_I \in X_I$. 
Since every $Q_n$ is non-empty, the sets $X_I$ are pairwise disjoint, which implies that the $x_I$ are pairwise distinct. Hence, the action of $G$ on $\{0,1\}^M$ contains $2^{\aleph_0}$ fixed points. 
Fixed points of this action are precisely the colourings $c \colon M \to \{0,1\}$ that are constant on the orbits of the action of $G$ on $M$. Thus, if $G$ had only finitely many orbits in its action on $M$, there could only be finitely many fixed points in the action of $G$ on $\{0,1\}^M$. We conclude that $G$ acts with infinitely many orbits on $M$. 
By homogeneity of $\bM^*$
the orbits of $G$ on $M$ correspond precisely to the isomorphism types
of the one-element substructures of $\bM^*$, which proves the claim.
\end{proof}

Since $\bM$ has a unique one-element substructure up to isomorphism, it follows that no homogeneous Ramsey expansion of $\bM$ is precompact.

\section{The structure \texorpdfstring{$\bN$}{N} and infinite profinite quotients}\label{sec:quotients}

For a topological group $G$ we denote by $G^0$ the intersection of the closed subgroups of finite index of $G$. We now construct a homogeneous structure $\bN$ in a finite relational language such that $G/G^0$ is infinite for $G=\Aut(\bN)$.

\subsection{Neutral sets and invisible colourings}

This subsection is only concerned with $W$. A \emph{colouring} of a set is a function from it to $\{0,1\}$. For a colouring $c$ and a finite subset $X$ of its domain we put
\[
c(X)\df\sum_{x\in X}c(x).
\]
Then $c(X\symdiff Y)\equiv_2 c(X)+c(Y)$ for all finite $X,Y$.

\begin{definition}\label{def:neutral}
A finite set $X\subseteq W$ is \emph{neutral} if it is of the form
\[
X=(B_1\symdiff B_1')\symdiff\cdots\symdiff(B_r\symdiff B_r'),\qquad r\geq 0,
\]
where $B_i$ and $B_i'$ are blocks of the same length, for every $1\leq i\leq r$. A colouring $c$ of $W$ is \emph{invisible} if $c(X)\equiv_2 0$ for every neutral $X\subseteq W$;
equivalently, if $c(B)\equiv_2 c(B')$ for any two blocks $B,B'$ of the same length.
\end{definition}

The neutral subsets of $W$ are closed under $\symdiff$, they are preserved by all automorphisms of $\bW$ by Lemma~\ref{lem:definable}, and they have an even number of elements since every block of length $n$ has $4^n$ elements. By Lemma~\ref{lem:cI}, the colouring $c_I$ is invisible for every $I\subseteq\omega\setminus\{0\}$.

\begin{lemma}\label{lem:invisible}
Let $S\subseteq W$ be finite, and let $c$ be a colouring of $S$ such that $c(X)\equiv_2 0$ for every neutral $X\subseteq S$. Then $c$ extends to an invisible colouring of $W$.
\end{lemma}
\begin{proof}
The finite subsets of $W$ form a vector space over the two-element field with addition $\symdiff$. The neutral sets form a subspace
$\mathcal V$, and so do the subsets of $S$; call the latter subspace $\mathcal P$. By assumption, the linear map $X\mapsto c(X)$ modulo $2$ on $\mathcal P$ vanishes on
$\mathcal P\cap\mathcal V$. Hence, it extends to a linear map on $\mathcal P+\mathcal V$ which vanishes on $\mathcal V$, and further to a linear map on the whole space. The values of the latter on the
singletons yield the desired colouring of $W$.
\end{proof}

\subsection{Construction of \texorpdfstring{$\bN$}{N}}\label{sec:N}

We are going to encode the parity of neutral sets by finitely many relations, using a Fra\"iss\'e limit. As the elements of $W$ are pairs, $\bW$ has algebraicity: the point $(x,y)$ is determined by any point with first coordinate $x$ and any point with second coordinate $y$.
This is an obstacle to amalgamation, see Remark~\ref{rem:copies}. We therefore first replace every element of $W$ by infinitely many copies.

\begin{definition}\label{def:Wo}
Put $N\df W\times\omega$ and denote, as for $\bM$, by $\pi$ the projection of $N$ onto $W$. The structure $\bWo$ has domain $N$ and the same signature as $\bW$, and its relations are the preimages of the relations of $\bW$ under $\pi$.

A finite set $X\subseteq N$ is \emph{neutral} if the set $\odd(X)$ of all $w\in W$ for which $|X\cap\pi^{-1}(w)|$ is odd is neutral.
\end{definition}

As for $\bM$, the relation $\pi(z)=\pi(z')$ has a quantifier-free definition in $\bWo$.
Hence, the automorphisms of $\bWo$ are precisely the permutations of $N$ which induce an automorphism of $\bW$ via $\pi$, and $\bWo$ is homogeneous.

Every colouring $c$ of $W$ induces a colouring of $N$ via $\pi$, given by $z\mapsto c(\pi(z))$. We denote the latter by $c$ as well.

\begin{lemma}\label{lem:neutral}
\begin{enumerate}
\item[(1)] The neutral subsets of $N$ are closed under $\symdiff$ and preserved by $\Aut(\bWo)$.
\item[(2)] Every neutral subset of $N$ has an even number of elements. In particular, a non-empty one has at least two.
\item[(3)] If $z\neq z'$ and $\pi(z)=\pi(z')$, then $\{z,z'\}$ is neutral.
\item[(4)] If $c$ is an invisible colouring of $W$, then $c(X)\equiv_2 0$ for every neutral $X\subseteq N$.
\item[(5)] Let $S\subseteq N$ be finite, and let $c'$ be a colouring of $S$ such that $c'(X)\equiv_2 0$ for every neutral $X\subseteq S$. Then there is an invisible colouring $c$ of $W$ such that $c'=c$ on $S$.
\end{enumerate}
\end{lemma}
\begin{proof}
Item (1) follows from $\odd(X\symdiff Y)=\odd(X)\symdiff\odd(Y)$ and the corresponding facts for $W$; (2) from $|X|\equiv_2\lvert\odd(X)\rvert$; (3) from $\odd(\{z,z'\})=\emptyset$; and (4) from $c(X)\equiv_2 c(\odd(X))$.

(5) By (3), $c'$ takes the same value on any two elements of $S$ with the same image under $\pi$. So $c'$ is induced by a colouring $c''$ of $\pi(S)$ via $\pi$. Every neutral $Y\subseteq\pi(S)$ equals $\odd(X)$ for a set $X\subseteq S$ containing precisely one element above each element of $Y$.
Then $X$ is neutral and $c''(Y)=c'(X)\equiv_2 0$. By Lemma~\ref{lem:invisible}, $c''$ extends to an invisible colouring of $W$.
\end{proof}

Let $\bA\in\Age(\bWo)$. We call $X\subseteq A$ neutral if its image under some embedding of $\bA$ into $\bWo$ is neutral.
Clearly, this does not depend on the embedding.

\begin{definition}\label{def:K}
By a \emph{pair} we mean a set with two elements. Let $\sigma$ be the signature of $\bW$ together with a quaternary symbol $O$ and a ternary
symbol $P$. Let $\cK$ be the class of all $(\bA,\varepsilon)$ where $\bA$ is a finite $\sigma$-structure and $\varepsilon$ is a colouring of $A$ such that the following hold.
\begin{enumerate}
\item[(K1)] The reduct of $\bA$ to the signature of $\bW$ belongs to $\Age(\bWo)$.
\item[(K2)] There is a linear order $<$ on the pairs in $A$ such that $O(z_1,z_2,z_1',z_2')$ holds if and only if
$z_1\neq z_2$, $z_1'\neq z_2'$ and $\{z_1,z_2\}<\{z_1',z_2'\}$.
\item[(K3)] If $P(z_1,z_2,z)$ holds, then $z_1\neq z_2$ and $P(z_2,z_1,z)$ holds.
\item[(K4)] Let $X\subseteq A$ be neutral and non-empty, and let $\{z_1,z_2\}$ be the largest pair contained in $X$, which we call the \emph{gate} of $X$. Then
\[
\varepsilon(X)\equiv_2\bigl|\{z\in X\mid P(z_1,z_2,z)\}\bigr|.
\]
\end{enumerate}
We view $\varepsilon$ as a unary relation, so that $\cK$ is a class of finite structures in a finite relational signature.
\end{definition}

By Lemma~\ref{lem:neutral}(2), every non-empty neutral set has at least two elements and therefore a gate. By (K4), the structure $\bA$ alone determines the parity of $\varepsilon(X)$ for every neutral $X\subseteq A$.

\begin{lemma}[Amalgamation]\label{lem:amalgamation}
Let $(\bA_1,\varepsilon_1),(\bA_2,\varepsilon_2)\in\cK$ induce the same substructure on $A_0\df A_1\cap A_2$. Then every strong amalgam in $\Age(\bWo)$ of the reducts of $\bA_1$ and $\bA_2$ to the signature of $\bW$
expands to a strong amalgam of $(\bA_1,\varepsilon_1)$ and $(\bA_2,\varepsilon_2)$ in $\cK$.
\end{lemma}
\begin{proof}
Put $A\df A_1\cup A_2$ and $\varepsilon\df \varepsilon_1\cup\varepsilon_2$. Call a pair in $A$ \emph{old} if it is contained in $A_1$ or in $A_2$, and \emph{new} otherwise. The linear orders on the
pairs in $A_1$ and on the pairs in $A_2$ agree on the pairs in $A_0$, so they have a common extension to a linear order on the old pairs. We put all new pairs
above all old ones, in any order. We keep the relation $P$ on $A_1$ and on $A_2$; moreover, for every new pair $\{z_1,z_2\}$ and
all $z\in A$ we let $P(z_1,z_2,z)$ hold if and only if $\varepsilon(z)=1$. No further triples belong to $P$.

Clearly, (K1)--(K3) hold. Let $X\subseteq A$ be neutral and non-empty. If $X\subseteq A_1$ or $X\subseteq A_2$, then (K4) holds for $X$ by assumption.
Otherwise, $X$ contains an element outside $A_1$ and an element outside $A_2$. These form a new pair, so the gate $\{z_1,z_2\}$ of $X$ is new as well. Hence, $P(z_1,z_2,z)$ is equivalent to $\varepsilon(z)=1$ for all $z\in X$,
and (K4) holds for $X$.
\end{proof}

\begin{rem}\label{rem:copies}
The class $\cK$ does not have the amalgamation property if $\bWo$ is replaced by $\bW$ throughout its definition. Let $x\neq x_0$ and $y\neq y_0$ be words, and put
\[
a\df (x,y_0),\qquad b\df (x_0,y),\qquad e\df (x,y).
\]
Consider two expansions of the structure which $\bW$ induces on $\{a,b,e\}$, both with $\varepsilon=0$ and $P=\emptyset$: in the first one $\{a,e\}<\{b,e\}$, and in the second one $\{b,e\}<\{a,e\}$, while $\{a,b\}$ is the least pair in both.
Then (K1)--(K4) hold, and the two structures agree on $\{a,b\}$. However, $e$ is the only element of $W$ with the same first coordinate as $a$ and the same second coordinate as $b$, and this is expressed by a quantifier-free formula. So in any amalgam over $\{a,b\}$ the two copies of $e$ have to be identified, which is impossible.
In $\bWo$ they may be distinct elements with the same image under $\pi$.
\end{rem}

The class $\cK$ is closed under substructures and isomorphisms. Since every element of $W$ has infinitely many copies in $\bWo$, the class $\Age(\bWo)$ has strong amalgamation. By Lemma~\ref{lem:amalgamation}, $\cK$ is therefore a Fra\"iss\'e class.
Let $(\bN,\varepsilon)$ be its Fra\"iss\'e limit, where $\bN$ is a $\sigma$-structure.

Recall that a countable structure all of whose finite substructures belong to $\cK$ is isomorphic to $(\bN,\varepsilon)$ if and only if it has the \emph{extension property}: for every finite substructure $\bA$ and every $\bB\in\cK$ with domain
$A\cup\{e\}$, $e\notin A$, which has $\bA$ as a substructure, there is an embedding of $\bB$ which is the identity on $A$. The same holds for $\Age(\bWo)$ and $\bWo$.

\begin{lemma}\label{lem:reduct}
The reduct of $\bN$ to the signature of $\bW$ is isomorphic to $\bWo$.
\end{lemma}
\begin{proof}
By (K1), it suffices to verify the extension property for $\Age(\bWo)$. Let $(\bA,\varepsilon)$ be a finite substructure of $(\bN,\varepsilon)$, and let $\bB\in\Age(\bWo)$ be an extension of the reduct of $\bA$ by one element~$e$.
Setting $\varepsilon(e)\df 0$ and $O=P\df \emptyset$ on $\{e\}$ we obtain an element of $\cK$, since $\{e\}$ has no non-empty neutral subset. By Lemma~\ref{lem:amalgamation}, applied to $(\bA,\varepsilon)$ and this structure, $\bB$ expands to an element of $\cK$ which extends $(\bA,\varepsilon)$.
The latter embeds into $(\bN,\varepsilon)$ over $A$.
\end{proof}

We may therefore assume that $\bN$ has domain $N=W\times\omega$ and is an expansion of $\bWo$.

\subsection{Recolouring, and homogeneity of \texorpdfstring{$\bN$}{N}}

We add colourings pointwise modulo $2$. In particular, for a colouring $c$ of $W$ we obtain a colouring $\varepsilon+c$ of $N$. The following lemma is the heart of the proof.

\begin{lemma}[Recolouring]\label{lem:recolouring}
If $c$ is an invisible colouring of $W$, then $(\bN,\varepsilon+c)$ is isomorphic to $(\bN,\varepsilon)$.
\end{lemma}
\begin{proof}
By Lemma~\ref{lem:neutral}(4) we have $(\varepsilon+c)(X)\equiv_2\varepsilon(X)$ for every neutral $X\subseteq N$. Hence, (K4) holds in $(\bN,\varepsilon+c)$, and all finite substructures of $(\bN,\varepsilon+c)$ belong to $\cK$.
It remains to verify the extension property. Let $(\bA,\varepsilon+c)$ be a finite substructure of $(\bN,\varepsilon+c)$, and let $(\bB,\varepsilon_B)\in\cK$ be an extension of it with domain $A\cup\{e\}$.

By the extension property of $\bWo$ there is $q\in N\setminus A$ such that the map $\iota\colon B\to N$ which fixes $A$ pointwise and sends $e$ to $q$ is an embedding with respect to the signature of $\bW$.
Put $\varepsilon_B^*\df \varepsilon_B+c\circ\iota$. Again by Lemma~\ref{lem:neutral}(4), this does not change the parity on neutral sets, so $(\bB,\varepsilon_B^*)\in\cK$. On $A$ we have
$\varepsilon_B^*=(\varepsilon+c)+c=\varepsilon$. Thus, $(\bB,\varepsilon_B^*)$ is an extension of the substructure $(\bA,\varepsilon)$ of $(\bN,\varepsilon)$.

We now realise $e$ by an element with the same image under $\pi$ as $q$. Consider the substructure of $(\bN,\varepsilon)$ on $A\cup\{q\}$. By the choice of $q$, there is a strong amalgam in $\Age(\bWo)$ of its reduct and the reduct of $\bB$ in which $e$ is another copy of $q$, i.e., $\pi(e)=\pi(q)$ holds with respect to the quantifier-free definition of this relation.
By Lemma~\ref{lem:amalgamation} it expands to a strong amalgam in $\cK$ of the substructure of $(\bN,\varepsilon)$ on $A\cup\{q\}$ and $(\bB,\varepsilon_B^*)$. By the extension property of $(\bN,\varepsilon)$, this
amalgam embeds into $(\bN,\varepsilon)$ over $A\cup\{q\}$; let $e'$ be the image of $e$. Then $\pi(e')=\pi(q)$, so $c(e')=c(q)$, and consequently
\[
(\varepsilon+c)(e')\equiv_2 \varepsilon(e')+c(e')\equiv_2 \bigl(\varepsilon_B(e)+c(q)\bigr)+c(q)\equiv_2 \varepsilon_B(e).
\]
Hence, the map fixing $A$ pointwise and sending $e$ to $e'$ is an embedding of $(\bB,\varepsilon_B)$ into $(\bN,\varepsilon+c)$.
\end{proof}

\begin{lemma}\label{lem:preserve}
Let $\varphi$ be an isomorphism between finite substructures of $\bN$, or an automorphism of $\bN$. Then $\varepsilon(\varphi(X))\equiv_2\varepsilon(X)$ for every neutral subset $X$ of the domain of $\varphi$.
\end{lemma}
\begin{proof}
We may assume $X\neq\emptyset$. Since $\bWo$ is homogeneous, $\varphi$ agrees on $X$ with an automorphism of $\bWo$, so $\varphi(X)$ is neutral. As $\varphi$ preserves $O$ and its complement, it sends the gate of $X$ to the gate of $\varphi(X)$. As it preserves $P$ and its complement, the claim follows from (K4) for $X$ and for $\varphi(X)$.
\end{proof}

\begin{prop}\label{prop:homogeneous}
The structure $\bN$ is homogeneous.
\end{prop}
\begin{proof}
Let $\varphi\colon\bA\to\bB$ be an isomorphism between finite substructures of $\bN$, and let $c'$ be the colouring of $A$ given by $c'(z)\equiv_2\varepsilon(\varphi(z))+\varepsilon(z)$.
By Lemma~\ref{lem:preserve}, $c'(X)\equiv_2 0$ for every neutral $X\subseteq A$. By Lemma~\ref{lem:neutral}(5) there is an invisible colouring $c$ of $W$ such that $c'=c$ on $A$.
Then $\varepsilon(\varphi(z))=(\varepsilon+c)(z)$ for all $z\in A$, so $\varphi$ is an isomorphism from the substructure of $(\bN,\varepsilon+c)$ on $A$ to the substructure of $(\bN,\varepsilon)$ on $B$.
By Lemma~\ref{lem:recolouring} and the homogeneity of $(\bN,\varepsilon)$, it extends to an isomorphism from $(\bN,\varepsilon+c)$ to $(\bN,\varepsilon)$. This isomorphism is an automorphism of $\bN$.
\end{proof}

\subsection{The quotient}

For every $n\geq 1$, an automorphism of $\bN$ either preserves the parity of the colour sums over all blocks of length $n$, or it swaps all of them. By Lemma~\ref{lem:recolouring}, these choices can be made independently for different $n$, which yields the desired quotient of $\Aut(\bN)$.

\begin{thm}\label{thm:main}
The structure $\bN$ is homogeneous in a finite relational language, and there is a continuous surjective homomorphism
\[
\theta\colon\Aut(\bN)\to\{0,1\}^{\omega\setminus\{0\}},
\]
where the right-hand side carries addition modulo $2$ and the product topology. In particular, for $G\df \Aut(\bN)$ the quotient $G/G^0$ has size $2^{\aleph_0}$.
\end{thm}
\begin{proof}
Homogeneity is Proposition~\ref{prop:homogeneous}. For $n\geq 1$ let $\mathcal F_n$ be the set of all $F\subseteq N$ which $\pi$ maps bijectively onto a block of length $n$. By Lemma~\ref{lem:definable}, every automorphism of $\bN$ preserves $\mathcal F_n$, and $F\symdiff F'$ is neutral for all $F,F'\in\mathcal F_n$, since $\odd(F\symdiff F')=\pi(F)\symdiff\pi(F')$.

Let $g\in G$ and $n\geq 1$. Pick $F\in\mathcal F_n$ and let $\theta_n(g)\in\{0,1\}$ be given by $\theta_n(g)\equiv_2\varepsilon(g(F))+\varepsilon(F)$. This does not depend on $F$: for $F'\in\mathcal F_n$, Lemma~\ref{lem:preserve} yields
\[
\varepsilon(g(F))+\varepsilon(g(F'))\equiv_2 \varepsilon(g(F\symdiff F'))\equiv_2 \varepsilon(F\symdiff F')\equiv_2 \varepsilon(F)+\varepsilon(F').
\]
For $g,h\in G$ we have $h(F)\in\mathcal F_n$, and hence
\[
\theta_n(g\circ h)\equiv_2 \bigl(\varepsilon(g(h(F)))+\varepsilon(h(F))\bigr)+\bigl(\varepsilon(h(F))+\varepsilon(F)\bigr)\equiv_2\theta_n(g)+\theta_n(h).
\]
So $\theta\df (\theta_n)_{n\geq1}$ is a homomorphism. It is continuous, since $\theta_n(g)$ depends only on the restriction of $g$ to a single finite set $F\in\mathcal F_n$.

For surjectivity, let $I\subseteq\omega\setminus\{0\}$, and let $c_I$ be the colouring from Lemma~\ref{lem:cI}, which is invisible. By Lemma~\ref{lem:recolouring} there is an isomorphism $g\colon(\bN,\varepsilon+c_I)\to(\bN,\varepsilon)$.
Then $g\in G$ and $\varepsilon(g(z))\equiv_2\varepsilon(z)+c_I(z)$ for all $z\in N$. Hence, for $F\in\mathcal F_n$,
\[
\theta_n(g)\equiv_2 \varepsilon(g(F))+\varepsilon(F)\equiv_2 c_I(F)= c_I(\pi(F)),
\]
which is odd if and only if $n\in I$.

Finally, each $\ker\theta_n$ is an open subgroup of index $2$, so $G^0\subseteq\bigcap_{n\geq 1}\ker\theta_n=\ker\theta$, and $\ker\theta$ has index $2^{\aleph_0}$ in $G$. Since $|G|\leq2^{\aleph_0}$, the claim follows.
\end{proof}

\begin{cor}\label{cor:sip}
The structure $\bN$ is not weakly $G$-finite. Moreover, the group $\Aut(\bN)$ has $2^{\aleph_0}$ closed normal subgroups, and it does not have the small index property.
\end{cor}
\begin{proof}
The first statement is immediate from Theorem~\ref{thm:main}, since $G^0$ has infinite index in $G=\Aut(\bN)$.

For $I\subseteq\omega\setminus\{0\}$ the groups $\bigcap_{n\in I}\ker\theta_n$ are closed, normal and, by surjectivity of $\theta$, pairwise distinct. There are no more than $2^{\aleph_0}$ closed subgroups since $\Aut(\bN)$ is Polish.

For the last statement, let $\mathcal U$ be a non-principal ultrafilter on $\omega\setminus\{0\}$, and let $H$ be the set of all $u\in\{0,1\}^{\omega\setminus\{0\}}$ with $\{n\mid u(n)=0\}\in\mathcal U$. Then $H$ is a subgroup of index $2$. It contains
all $u$ with finite support, so it is dense and hence not open. The group $\theta^{-1}(H)$ has index $2$ in $\Aut(\bN)$. If it were open, then so would be its image $H$ under $\theta$, since continuous surjective homomorphisms between Polish groups are open; a contradiction.
\end{proof}

\subsection{Further properties and variants}\label{sec:remarks}

We collect some further properties of $\bN$, concerning algebraicity, reducts, Ramsey expansions, imaginaries and finite boundedness. We then explain how to obtain other profinite quotients by replacing $\{0,1\}$ with $\mathbb Z/m$.

\begin{rem}
The signature $\sigma$ consists of the seventeen quaternary symbols $C_{ij}$ and $O$, the eight binary symbols $D_{i,e}$, and the ternary symbol $P$. By Lemma~\ref{lem:amalgamation}, $\cK$ has strong amalgamation, so $(\bN,\varepsilon)$ has no algebraicity, and hence neither has its reduct $\bN$.
\end{rem}

\begin{rem}\label{rem:Nreducts}
The structure $\bN$ is a counterexample to Thomas' conjecture as well. For $n\geq 1$ let $E_n$ consist of all pairs of enumerations of sets $F,F'\in\mathcal F_n$ such that $\varepsilon(F)\equiv_2\varepsilon(F')$. By the proof of Theorem~\ref{thm:main}, $E_n$ is preserved by $\Aut(\bN)$, and hence definable in $\bN$. For $I\subseteq\omega\setminus\{0,1\}$ let $\bN_I$ be the expansion of $\bWo$ by all $E_n$ with $n\in I$; it is a first-order reduct of $\bN$. Then, similarly to Theorem~\ref{thm:reducts}, $\bN_I$ is a first-order reduct of $\bN_J$ if and only if $I\subseteq J$.
To see this, let $n\geq 2$ and let $\bs$ be a chain of length $n$. By the extension property, every fibre of $\pi$ contains infinitely many elements of each colour. Hence, there is a permutation $h$ of $N$ with $\pi\circ h=\pi$ and $\varepsilon(h(z))\equiv_2\varepsilon(z)+f_\bs(\pi(z))$ for all $z\in N$. Then $h$ is an automorphism of $\bWo$, and by the Separation Lemma it preserves $E_m$ for every $m\neq n$. It violates $E_n$, since it changes the parity of $\varepsilon(F)$ if $\pi(F)$ is induced by $\bs$, but not if $\pi(F)$ is induced by any other chain of length $n$; such a chain exists because $n\geq 2$.
\end{rem}

\begin{rem}
No homogeneous Ramsey expansion of $\bN$ is precompact. This is shown as in Theorem~\ref{thm:ramsey}, using the sets of all colourings $c$ of $N$ such that, for all $n\geq 1$ and all $F\in\mathcal F_n$, the sum $c(F)$ is odd if and only if $n\in I$.
\end{rem}

\begin{rem}\label{rem:imaginaries}
Recall that an $\omega$-categorical structure $\bA$ has \emph{weak elimination of imaginaries} if for every $e\in A^{\mathrm{eq}}$ there is a finite tuple $b$ of elements of $A$ such that $e\in\operatorname{dcl}^{\mathrm{eq}}(b)$ and $b\in\operatorname{acl}^{\mathrm{eq}}(e)$; it has \emph{very weak elimination of imaginaries} if some expansion of it by finitely many imaginary sorts has weak elimination of imaginaries. Whether all finitely homogeneous structures have the latter property is mentioned as an open problem in~\cite[Example~9.5]{NuezGonzalezGhadernezhadMarimonPinsker2026}, with reference to~\cite[Problem~18]{Cherlin2022}. The structure $\bN$ shows that this is not the case. Problem~18 itself asks about classes determined by finitely many constraints, whereas $\bN$ is not finitely bounded (Remark~\ref{rem:bounds}).

To see this, suppose that an expansion $\bN^\star$ of $\bN$ by finitely many imaginary sorts has weak elimination of imaginaries. Let $G\df\Aut(\bN) = \Aut(
\bN^\star)$, and let $S$ be the set of all elements of $\bN^\star$ with finite $G$-orbit, so $S$ consists precisely of those elements of $\bN^\star$ that are algebraic over $\emptyset$. Since $G$ has only finitely many orbits on each sort, $S$ is finite, and so the pointwise stabiliser $G_{(S)}$ has finite index in $G$. Let $H$ be any closed subgroup of finite index in $G$. Then $H$ is open, and hence it is the stabiliser of some $e\in N^{\mathrm{eq}}$, whose $G$-orbit is finite, i.e., $e$ is algebraic over $\emptyset$. Pick a finite tuple $b$ of elements of $\bN^\star$ for $e$ as in the definition of weak elimination of imaginaries. Since $b$ is algebraic over $e$, it is algebraic over $\emptyset$, so all its entries belong to $S$. Since $e$ is definable from $b$, we obtain $G_{(S)}\subseteq H$. Hence, $G_{(S)}\subseteq G^0$, so $G^0$ has finite index in $G$, contradicting Theorem~\ref{thm:main}.
\end{rem}

\begin{rem}\label{rem:bounds}
The structure $\bN$ is not finitely bounded. To see this, we first show that there are arbitrarily large finite subsets of $W$ which are minimal among the non-empty neutral ones. Suppose that all such minimal sets have at most $k$ elements. If $X$ is neutral and $Y\subseteq X$ is neutral, then so is $X\setminus Y=X\symdiff Y$; hence, every neutral set is a disjoint union of neutral sets with at most $k$ elements. Since $\bW$ is $\omega$-categorical, the latter fall into finitely many orbits under $\Aut(\bW)$, so by Lemma~\ref{lem:definable} there is $m\geq 1$ such that all of them, and hence all neutral sets, can be written as in Definition~\ref{def:neutral} using only blocks of length at most $m$. Let $\bs\neq\bt$ be chains of length $m+1$, and let $B$ and $B'$ be blocks induced by $\bs$ and $\bt$, respectively. By the Separation Lemma, $f_\bs(X)\equiv_2 0$ for every neutral $X$, but $f_\bs(B\symdiff B')\equiv_2 1$, a contradiction.

Now let $X\subseteq N$ be a finite set on which $\pi$ is injective and such that $\pi(X)$ is minimal among the non-empty neutral subsets of $W$. Pick distinct $p,b\in X$, and let $q\in N\setminus X$ be such that $\pi(q)=\pi(p)$. The non-empty neutral subsets of $A\df X\cup\{q\}$ are precisely $X$, $\{p,q\}$, and $X'\df (X\setminus\{p\})\cup\{q\}$. Let $\bA$ be the expansion of the structure induced by $\bWo$ on $A$ by any linear order on the pairs in which $\{q,b\}$ is the largest, and by $P\df \{(q,b,q),(b,q,q)\}$.
We claim that $\bA$ does not embed into $\bN$, but all its proper substructures do. Since $X$ can be chosen arbitrarily large, this implies that $\bN$ is not finitely bounded.

A finite $\sigma$-structure embeds into $\bN$ if and only if it has a colouring $\varepsilon$ with which it belongs to $\cK$. For $\bA$, condition (K4) requires $\varepsilon(X)\equiv_2 0$, $\varepsilon(\{p,q\})\equiv_2 0$ and $\varepsilon(X')\equiv_2 1$, as only the gate of $X'$ is $\{q,b\}$. This is impossible since $X'=X\symdiff\{p,q\}$. If we remove an element other than $p$ from $\bA$, then $X'$ is no longer a subset, and we can take $\varepsilon=0$. If we remove $p$, then $X'$ is the only non-empty neutral subset, and we can set $\varepsilon(q)\df 1$ and $\varepsilon(z)\df 0$ for $z\neq q$.
\end{rem}

\begin{rem}\label{rem:m}
The same argument works with $\mathbb Z/m$ instead of $\{0,1\}$, for every $m\geq 2$, and yields a homogeneous structure in a finite relational signature whose automorphism group maps continuously onto $(\mathbb Z/m)^{\omega\setminus\{0\}}$. We list the necessary changes.
\begin{itemize}
\item In Definition~\ref{def:word}, words take values in $\{0,\dots,m-1\}$, so that the trees are $m$-ary branching, $\Delta$-blocks have $m^{|\Delta|}$ elements, and blocks of length $n$ in $W$ have $m^{2n}$ elements. We let $f_\bs(x,y)=1$ if $x(d)=y(d)=1$ for all $d\in D_\bs$, and $f_\bs(x,y)=0$ otherwise. In the proof of the Separation Lemma, which now holds modulo $m$, the involution is replaced by a cyclic shift of order $m$ at the level $d$.
\item Neutral sets are replaced by the elements of the subgroup of all finitely supported functions $v\colon W\to\mathbb Z/m$ which is generated by the differences of the characteristic functions of two blocks of the same length. Since the values of such $v$ sum up to $0$, the support of $v\neq 0$ has at least two elements, and hence a gate.
\item Both $\varepsilon$ and $P$ take values in $\mathbb Z/m$, and are encoded by $m-1$ relations each. Condition (K4) becomes $\sum_{z}v(z)\,\varepsilon(z)=\sum_{z}v(z)\,P(z_1,z_2,z)$, where $\{z_1,z_2\}$ is the gate of the support of~$v$.
\item In the proof of Lemma~\ref{lem:invisible}, the extension of the linear map exists since $\mathbb Z/m$ is injective as a module over itself.
\end{itemize}
\end{rem}

\begin{rem}\label{rem:bounded}
It follows that every second-countable abelian profinite group $K$ of bounded exponent is a topological factor of the automorphism group of a finitely homogeneous structure. Indeed, let $m\geq 2$ be a multiple of the exponent of $K$. By Remark~\ref{rem:m}, it suffices to find a continuous homomorphism from $(\mathbb Z/m)^{\omega\setminus\{0\}}$ onto $K$. Let $K=U_0\supseteq U_1\supseteq\cdots$ be open subgroups which form a basis of neighbourhoods of $0$. For every $i\geq 0$ the group $U_i/U_{i+1}$ is finite, so we can pick finitely many elements of $U_i$ which generate $U_i$ modulo $U_{i+1}$. Let $k_1,k_2,\ldots$ be an enumeration of all these elements, in the order of increasing $i$, and consider the map
\[
(\mathbb Z/m)^{\omega\setminus\{0\}}\to K,\qquad u\mapsto\sum_{j\geq 1}u(j)\,k_j.
\]
It is well defined since $m k_j=0$ for all $j\geq 1$, and since for every $i\geq 0$ all but finitely many $k_j$ belong to $U_i$, so that the sum converges. Clearly, it is a continuous homomorphism. Its image is dense since the elements $k_j$ generate $K$ modulo every $U_i$, and it is compact; hence, it equals $K$.

Note that the structure depends only on $m$. For $m=2$ we can take $\bN$ itself; in particular, every closed subgroup of $\{0,1\}^{\omega\setminus\{0\}}$ is a topological factor of $\Aut(\bN)$.
\end{rem}

\subsection*{AI disclosure} 
 ChatGPT Astra 6.3 produced a first counterexample to Thomas' conjecture based on the preprint~\cite{BodirskyHubickaKonecny2026}. Together with ChatGPT Astra 6.3 and Claude Opus 5.5 we polished the result and present our conceptualisation of it here. The construction in Section~\ref{sec:quotients} and its presentation were worked out with the assistance of Claude. We take full responsibility for the entire content of the paper.

\printbibliography

\end{document}